\documentclass[a4paper, 12pt,oneside,reqno]{amsart}
\usepackage[width=153mm,height=236mm,top=28mm,footskip=12mm]{geometry}

\usepackage{amssymb,amsmath,amsthm}
\usepackage[T2A]{fontenc}
\usepackage[breaklinks=true]{hyperref}

\usepackage{xcolor}

\usepackage{bbm}
\usepackage{graphicx}

\newtheorem{main}{Theorem}

\newtheorem{lemma}{Lemma}[section]
\newtheorem{corollary}[lemma]{Corollary}
\theoremstyle{definition}
\newtheorem{example}[lemma]{Example}
\DeclareMathOperator{\ad}{ad}
\DeclareMathOperator{\Der}{Der}
\DeclareMathOperator{\End}{End}
\DeclareMathOperator{\var}{var}
\DeclareMathOperator{\sgn}{sgn}

\newcommand{\cL}{\mathcal{L}}
\newcommand{\cR}{\mathcal{R}}
\newcommand{\cU}{\mathcal{U}}
\newcommand{\cI}{\mathcal{I}}

\newcommand{\cM}{\mathcal{M}}
\newcommand{\cA}{\mathcal{A}}
\newcommand{\cN}{\mathcal{N}}

\newcommand{\dd}{\partial}
\newcommand{\paper}[2]{\href{#1}{\emph{#2}}}
\newcommand{\doi}[2]{\paper{https://doi.org/#1}{#2}}
\title{Solvable Lie algebras satisfying the standard identity of degree five}

\author{Nurlan Ismailov}
\address{Astana IT University,
Mangilik El avenue, 55/11, Business center EXPO, block C1,
Astana, 010000, Kazakhstan and Institute of Mathematics and Mathematical Modeling, Almaty, 050010, Kazakhstan}
\email{nurlan.ismail@gmail.com}

\author{Farukh Mashurov}
\address{SDU University, Kaskelen, Kazakhstan}
\email{f.mashurov@gmail.com}

\subjclass[2020]{Primary 17B30; Secondary 17B66, 17B65}

\keywords{Lie algebras, Witt algebra, solvability, nilpotency}
\begin{document}
\maketitle

$$\textit{Dedicated to Ivan Shestakov on the occasion of his 80th birthday.}$$

\begin{abstract}
We show that if a solvable Lie algebra $L$ over a field of characteristic zero satisfies the standard Lie identity of degree five, then its second derived algebra $L''$ is nilpotent. If $L^{(d)}=0$ for some $d\ge 3$, the class of $L''$ is at most $3\cdot 2^{d-3}-2$. In particular, we prove the conjecture of Tulenbaev, Umirbaev and Zhelyabin on solvable Lie algebras in the variety generated by the Witt algebra $W_1$.
\end{abstract}

\section{Introduction}

Throughout the paper, $\mathbb{F}$ is a field of characteristic zero. Let $W_1=\Der_\mathbb{F} \mathbb{F}[t]$, and write $\dd_t=\frac{d}{dt}$.  For a Lie algebra $\cL$, let $\operatorname{var}(\cL)$
denote the variety defined by its polynomial identities.
We write $\cL'=[\cL,\cL]$ and $\cL''=[\cL',\cL']$
for the first and second derived algebras of $\cL$,
respectively.

A solvable Lie algebra in $\var(W_1)$ need not have a nilpotent derived algebra. Indeed, Mishchenko constructed a solvable Lie algebra $\cM\in\var(W_1)$ \cite[Proposition-2.1 and Theorem-2.1]{Mish} for which $\cM'$ is not nilpotent, although $\cM''$ is abelian.

On the other hand, the derived algebra $\cL'=[\cL,\cL]$ of a finite-dimensional solvable Lie algebra $\cL$ is nilpotent \cite{Jacobson}. In a setting without a finite-dimensionality assumption, Razmyslov \cite[Theorem-3]{Raz73} proved that the derived algebras in every proper subvariety of $\var(\mathfrak{sl}_2(\mathbb{F}))$ are nilpotent of bounded class. Hence $\cL'$ is nilpotent for every solvable $\cL\in\var(\mathfrak{sl}_2(\mathbb{F}))$, since $\var(\cL)$ is proper: $\mathfrak{sl}_2(\mathbb{F})$ is not solvable.
The vector fields $\dd_t,t\dd_t,t^2\dd_t$ span a copy of $\mathfrak{sl}_2(\mathbb{F})$ in $W_1$, but Mishchenko's example shows that the same conclusion fails in $\var(W_1)$.

The question of whether the square $\cA^2$ of every solvable algebra $\cA$ is nilpotent has also been studied for other classes of algebras, including Jordan, alternative, and Novikov algebras.

In 1966, Zhevlakov \cite{Zhev} proved that every locally
solvable Jordan algebra is locally nilpotent.  In 1985, Medvedev and Zelmanov
\cite{MZ} proved that the square of every solvable Jordan
algebra is nilpotent, even for infinitely many generators. 

For alternative algebras, Pchelintsev \cite{Pch} proved that the square
of a solvable algebra is nilpotent. Shestakov \cite{Shest} gave a bound
for its nilpotency index in terms of the derived length. 

For a unital associative algebra with solvable commutator Lie algebra,
Zalesskii and Smirnov \cite{ZS} and, independently, Sharma and
Srivastava \cite{SS} proved that the ideal generated by
$[[[x_1,x_2],[x_3,x_4]],x_5]$ is nilpotent. For a Poisson algebra with
solvable Lie bracket, Siciliano and Usefi \cite{SU} proved
that the corresponding Poisson ideal is nilpotent under the associative
product.
For a transposed Poisson algebra $A$ over a field of
characteristic different from two with solvable Lie bracket,
Mashurov \cite{MashTP} proved that the commutator
ideal $[A,A]$ is nilpotent under the associative product.

For Novikov algebras, Dotsenko, Ismailov and Umirbaev \cite{DIU}
proved that $\cN^{(-)}$ is solvable if and only if $\cN$ satisfies
an identity which does not hold in all Novikov algebras. For products
of commutator ideals in Novikov, bicommutative and assosymmetric
algebras, see \cite{KMNZ}.

Tulenbaev, Umirbaev and Zhelyabin \cite{TUZ} proved that the commutator ideal of a Lie-solvable Novikov algebra over a field of characteristic different from $2$ is right nilpotent. Combined with a result of Shestakov and Zhang \cite{SZ}, this implies that the square of the commutator ideal is nilpotent. This led to the following question \cite[Conjecture~3]{TUZ}:

\begin{quote}
\itshape
If $L$ is a solvable algebra of the variety of algebras generated by the Witt algebra $W_1$, then is it true that $[[L,L],[L,L]]$ is nilpotent?
\end{quote}

We answer this question affirmatively by proving a more general result for solvable Lie algebras satisfying the standard Lie identity of degree five:
\begin{equation}\label{standard}
 \sum_{\sigma\in S_4}\sgn(\sigma)
 [[[[x,x_{\sigma(1)}],x_{\sigma(2)}],x_{\sigma(3)}],x_{\sigma(4)}]=0.
\end{equation}
For any Lie algebra $\cL$, we write
$$
\begin{aligned}
\cL^{(0)}&=\cL, & \cL^{(i+1)}&=[\cL^{(i)},\cL^{(i)}],\\
\gamma_1(\cL)&=\cL, & \gamma_{i+1}(\cL)&=[\gamma_i(\cL),\cL].
\end{aligned}
$$
In particular, $\cL^{(1)}=\cL'$ and $\cL^{(2)}=\cL''$. The Lie algebra $\cL$ is solvable if $\cL^{(d)}=0$ for some $d$. We say that $\cL$ has
nilpotency class at most $c$ if $\gamma_{c+1}(\cL)=0$. 
\begin{main}\label{main}
Let $\cL$ be a solvable Lie algebra satisfying \eqref{standard}. We write 
Then $\cL''$ is nilpotent. If $\cL^{(d)}=0$ for some $d\geq3$, then
the nilpotency class of $\cL''$ is at most $3\cdot2^{d-3}-2$.
\end{main}

The bound is sharp for $d=3$, as shown by Mishchenko's example $\cM$ with nonzero abelian second derived algebra. It is also sharp for $d=4$, as shown by Example~\ref{sharp}.

It is well-known that the algebra $W_1$ satisfies \eqref{standard}, and hence so does every algebra in $\var(W_1)$ \cite{Raz}. Consequently, we obtain the following result.

\begin{corollary}\label{witt}
Let $\cL$ be a solvable Lie algebra in $\var(W_1)$. Then $\cL''$ is
nilpotent.
\end{corollary}

The proof of Theorem 1 uses the operators introduced by Razmyslov. We discuss their properties in Section 2 and prove the theorem in Section 3.

\section{Razmyslov's operators and the second derived algebra}

Let $\cL$ be a Lie algebra. Write $\ad x(u)=[x,u]$ and put
$$
 T(x,y,z)=\ad[x,y]\,\ad z+\ad[y,z]\,\ad x+\ad[z,x]\,\ad y.
$$
Products of operators act from right to left. Since
$\ad[x,y]=[\ad x,\ad y]$, we have
$$
 T(x_1,x_2,x_3)u
 =\sum_{\sigma\in S_3}\sgn(\sigma)
 [[[u,x_{\sigma(1)}],x_{\sigma(2)}],x_{\sigma(3)}].
$$
Razmyslov \cite[p.~555]{Raz} writes this operator as
$\langle x_1,x_2,x_3\rangle$, with the operators acting on the right.
Thus $u\langle x_1,x_2,x_3\rangle$ in his notation is
$T(x_1,x_2,x_3)u$ in ours. See also \cite[\S2]{PR}.

Denote by $\cR$ the associative subalgebra of $\End_\mathbb{F}\cL$ generated
by the operators $T(x,y,z)$, without adjoining the identity.
For a subspace $\cU$ of $\cL$, we write
$$
 \cR^r\cU=\operatorname{span}_\mathbb{F}
 \{A_1\cdots A_ru\mid A_1,\ldots,A_r\in\cR,\ u\in\cU\}
 \qquad(r\geq1).
$$

We first obtain an operator description of the second derived algebra
$\mathcal{L}''$ in terms of the associative algebra $\mathcal{R}$. The next lemma
holds for an arbitrary Lie algebra $\mathcal{L}$.
\begin{lemma}\label{images}
For every Lie algebra $\cL$, we have $\cL''=\cR\cL$.
\end{lemma}

\begin{proof}
By definition,
\begin{equation}\label{T}
 T(x,y,z)u=[[x,y],[z,u]]+[[y,z],[x,u]]+[[z,x],[y,u]].
\end{equation}
Thus, $\cR\cL\subseteq\cL''$.
Alternating $z$ and $u$ in \eqref{T}, we get
$$
 2[[x,y],[z,u]]=T(x,y,z)u-T(x,y,u)z.
$$
Since the elements on the left span $\cL''$, we have
$\cL''\subseteq\cR\cL$.
\end{proof}

From now on, we assume that $\cL$ satisfies the standard
identity \eqref{standard}.

Razmyslov \cite[Proposition~4.1, p.~566]{Raz} proved that
the identities (1.3) and (1.4) of his paper follow from
\eqref{standard}. In our notation, these identities take
the form
\begin{equation}\label{Raz-identities}
 TS=ST,\qquad [\ad x,T]y=[\ad y,T]x,
\end{equation}
where $T,S$ are arbitrary generators of $\cR$ and
$x,y\in\cL$.

The following lemma extends these identities to arbitrary
elements of $\cR$.

\begin{lemma}\label{operators}
The algebra $\cR$ is commutative and, for all $A\in\cR$
and $x,y\in\cL$, we have
\begin{equation}\label{sym}
 [\ad x,A]\in\cR,\qquad [\ad x,A]y=[\ad y,A]x.
\end{equation}
\end{lemma}

\begin{proof} The commutativity of $\cR$ follows immediately from
\eqref{Raz-identities}.
By the Jacobi identity, $\ad x$ is a derivation.
Applying it to \eqref{T}, we obtain
\begin{align*}
 [x,T(u,v,w)y]
 &=T([x,u],v,w)y+T(u,[x,v],w)y\\
 &\quad+T(u,v,[x,w])y+T(u,v,w)[x,y].
\end{align*}
Hence
$$
 [\ad x,T(u,v,w)]
 =T([x,u],v,w)+T(u,[x,v],w)+T(u,v,[x,w]).
$$
Since $[\ad x,AB]=[\ad x,A]B+A[\ad x,B]$, it follows that
$[\ad x,\cR]\subseteq\cR$.

 To extend the second equality to products,
suppose that it holds for $A,B\in\cR$. Since $[\ad x,A]\in\cR$,
we have
\begin{align*}
 [\ad x,AB]y
 &=B[\ad x,A]y+A[\ad x,B]y\\
 &=B[\ad y,A]x+A[\ad y,B]x=[\ad y,AB]x.
\end{align*}
The statement follows by induction and linearity.
\end{proof}

The following lemma relates the derived series of $\mathcal{L}$ and the lower
central series of $\mathcal{L}''$ through the action of the commutative
associative algebra $\mathcal{R}$.

\begin{lemma}\label{ideal}
For any subspace $\cU$ of $\cL$,
any ideal $\cI$ of $\cL$ and any $A\in\cR$, we have
\begin{equation}\label{two}
 [A\cU,A\cU]=A^2[\cU,\cU],\qquad [\cI,\cL'']\subseteq\cR\cI.
\end{equation}
\end{lemma}

\begin{proof}
By Lemma~\ref{operators},
\begin{equation}\label{bracket}
 [x,Ay]=A[x,y]+[\ad x,A]y=A[x,y]+[\ad y,A]x.
\end{equation}
Replace $x$ by $Ax$ in \eqref{bracket}. Since $A$ commutes with
$[\ad y,A]\in\cR$, we obtain
\begin{align*}
 [Ax,Ay]
 &=A[Ax,y]+[\ad y,A]Ax\\
 &=A[Ax,y]+A\bigl([y,Ax]-A[y,x]\bigr)=A^2[x,y].
\end{align*}
This gives the first equality.

If $x\in\cI$ and $y\in\cL$, then $[x,y]\in\cI$. Hence
$$
 [x,Ay]=A[x,y]+[\ad y,A]x\in\cR\cI.
$$
By Lemma~\ref{images} we have
$[\cI,\cL'']=[\cI,\cR\cL]\subseteq\cR\cI$.
\end{proof}
By iterating the second inclusion in \eqref{two}, we obtain the following
estimate for the terms of the lower central series of $\mathcal{L}''$ in
terms of the powers of $\mathcal{R}$.
\begin{corollary}\label{gamma}
Let $\cL$ be a Lie algebra satisfying the standard identity \eqref{standard}. Then for all $s,r\geq1$, we have
$$
 \gamma_{s+r}(\cL'')\subseteq\cR^r\gamma_s(\cL'').
$$
In particular, $\gamma_n(\cL'')\subseteq\cR^n\cL$ for every $n\geq1$.
\end{corollary}

\begin{proof}
By the Jacobi identity, the bracket of two ideals of $\cL$ is again
an ideal of $\cL$. Since $\cL''$ is an ideal of $\cL$, so is each
$\gamma_s(\cL'')$. Lemma~\ref{ideal} gives
$$
 \gamma_{s+1}(\cL'')=[\gamma_s(\cL''),\cL'']
 \subseteq\cR\gamma_s(\cL'').
$$
Applying this inclusion $r$ times we obtain the first statement.
For the second, we start with $\gamma_1(\cL'')=\cL''=\cR\cL$.
\end{proof}

\section{Proof of Theorem~1}

If $\cL^{(3)}=0$, then $[\cL'',\cL'']=0$.
The bound is sharp in this case, since $M''\neq 0$
in Mishchenko's example.

Suppose that $\cL^{(d)}=0$ for some $d\geq 4$
and fix $A\in\mathcal R$.
We first establish a uniform bound on the nilpotency
indices of the elements of $\mathcal R$ in terms of $d$.

By Lemmas~2.1 and~2.3, we have
$$
A\cL\subseteq\cL'',\qquad
A^2\cL'=[A\cL,A\cL]
\subseteq[\cL'',\cL'']=\cL^{(3)}.
$$
Applying Lemma~2.3 once more, we obtain
$$
A^4\cL''=[A^2\cL',A^2\cL']
\subseteq[\cL^{(3)},\cL^{(3)}]=\cL^{(4)}.
$$
Since $A\cL\subseteq\cL''$, it follows that
$$
A^5\cL=A^4(A\cL)
\subseteq A^4\cL''\subseteq\cL^{(4)}.
$$

Set $m_4=5$ and $m_{k+1}=2m_k+1$ for $k\geq 4$.
We claim that
$$
A^{m_k}\cL\subseteq\cL^{(k)}
\qquad (k\geq 4).
$$
The case $k=4$ has already been established.
Suppose that the inclusion holds for some $k\geq 4$.
By Lemma~2.3, we obtain
$$
A^{2m_k}\cL'
=[A^{m_k}\cL,A^{m_k}\cL]
\subseteq[\cL^{(k)},\cL^{(k)}]
=\cL^{(k+1)}.
$$
Since $A\cL\subseteq\cL''\subseteq\cL'$, we have
$$
A^{m_{k+1}}\cL
=A^{2m_k+1}\cL
=A^{2m_k}(A\cL)
\subseteq A^{2m_k}\cL'
\subseteq\cL^{(k+1)}.
$$
This proves the claim by induction.

Since $m_{k+1}+1=2(m_k+1)$, we have
$$
m_d=2^{d-4}(m_4+1)-1
=3\cdot 2^{d-3}-1.
$$
Consequently,
$$
A^{m_d}\cL\subseteq\cL^{(d)}=0
$$
for every $A\in\mathcal R$.

Set $m=m_d$. We now show that $\mathcal R^m=0$.
Let $A_1,\ldots,A_m\in\mathcal R$.
For arbitrary $t_1,\ldots,t_m\in F$, we have
$$
(t_1A_1+\cdots+t_mA_m)^m=0.
$$
Since $\mathbb{F}$ is infinite, the coefficient of
$t_1\cdots t_m$ vanishes. Hence, by the commutativity
of $\mathcal R$ established in Lemma~2.2, we obtain
$$
0=\sum_{\sigma\in S_m}
A_{\sigma(1)}\cdots A_{\sigma(m)}
=m!A_1\cdots A_m.
$$
Since $\operatorname{char}\mathbb{F}=0$, it follows that
$A_1\cdots A_m=0$. Thus $\mathcal R^m=0$.

Finally, by Corollary~2.4, we have
$$
\gamma_m(\cL'')\subseteq\mathcal R^m\cL=0.
$$
Therefore, the nilpotency class of $\cL''$ is at most
$m-1=3\cdot 2^{d-3}-2$.

\begin{example}[Sharpness for $d=4$]\label{sharp}
We consider the $14$-dimensional Lie algebra
$$
 \cL=t\mathbb{F}[t]\dd_t\big/t^{15}\mathbb{F}[t]\dd_t.
$$
As a quotient of a subalgebra of $W_1$, it belongs to $\var(W_1)$. Define by $e_i$  the images of $t^{i+1}\dd_t$, then 
$0\leq i\leq13$, form a basis of $\cL$ and
$$
 [e_i,e_j]=(j-i)e_{i+j},\qquad e_k=0\quad(k\geq14).
$$
Taking brackets successively with $e_0,e_1,e_3$, we get
$$
 \cL'=\langle e_1,\ldots,e_{13}\rangle,\qquad
 \cL''=\langle e_3,\ldots,e_{13}\rangle,\qquad
 \cL'''=\langle e_7,\ldots,e_{13}\rangle.
$$
That is, we have $\cL^{(4)}=0$. Moreover, $e_3,e_4\in\cL''$ and
$$
 0\ne(\ad e_3)^3e_4=4[e_3,e_{10}]=28e_{13}\in\gamma_4(\cL'').
$$
Since $\gamma_5(\cL'')=0$ by the Theorem~\ref{main}, $\cL''$ has
nilpotency class $4$.
\end{example}

The following example shows that the second derived algebra
of an arbitrary solvable Lie algebra need not be nilpotent.
In fact, we construct a solvable Lie subalgebra of $W_2$
of derived length four whose second derived algebra is not
nilpotent. Consequently, Corollary \ref{witt} fails if $W_1$ is
replaced by $W_n$ for any $n\geq 2$.

\begin{example}[Vector fields in several variables]\label{plane}

In $W_2=\Der_\mathbb{F} \mathbb{F}[x,y]$, consider the subalgebra studied in \cite{ESS}
for $n=2$,
$$
 \cL=(\mathbb{F}+\mathbb{F}x)\dd_x+(\mathbb{F}[x]+y\mathbb{F}[x])\dd_y.
$$
We have $[\dd_x,x\dd_x]=\dd_x$ and
$[\dd_x,(p+yq)\dd_y]=(p'+yq')\dd_y$ for $p,q\in \mathbb{F}[x]$.
Differentiation maps $\mathbb{F}[x]$ onto itself. Moreover,
$$
 [(p+yq)\dd_y,(r+ys)\dd_y]=(ps-qr)\dd_y.
$$
It follows that
$$
 \begin{aligned}
 \cL'&=\mathbb{F}\dd_x+(\mathbb{F}[x]+y\mathbb{F}[x])\dd_y,\\
 \cL''&=(\mathbb{F}[x]+y\mathbb{F}[x])\dd_y,\\
 \cL'''&=\mathbb{F}[x]\dd_y,\qquad \cL^{(4)}=0.
 \end{aligned}
$$
Both $y\dd_y$ and $\dd_y$ belong to $\cL''$. Since
$[y\dd_y,\dd_y]=-\dd_y$, we have $\dd_y\in\gamma_r(\cL'')$
for every $r\geq1$. Thus $\cL''$ is not nilpotent.
The same example works for all $n\geq2$, since $W_2$ embeds into $W_n$.
\end{example}

\section*{Acknowledgments}

The authors are supported by grant AP26199089 from the Ministry of Science and Higher Education of the Republic of Kazakhstan.

The authors thank Shenzhen International Center for Mathematics, Southern University of Science and Technology for
its hospitality and excellent working conditions during a visit in which part of this work was carried out.

\end{document}